\documentclass[11pt]{amsart}
\usepackage{amsmath,amssymb,amsthm}
\usepackage{enumitem}
\usepackage{xcolor}
\usepackage[colorlinks=true,linkcolor=blue,citecolor=blue,urlcolor=blue]{hyperref}
\usepackage{microtype}

\newtheorem{theorem}{Theorem}[section]
\newtheorem{lemma}[theorem]{Lemma}

\newtheorem{corollary}[theorem]{Corollary}
\newtheorem{conjecture}[theorem]{Conjecture}

\newtheorem{sublemma}{}[theorem]
\theoremstyle{definition}

\DeclareMathOperator{\cl}{cl}

\DeclareMathOperator{\GF}{GF}
\DeclareMathOperator{\PG}{PG}

\newcommand{\cU}{\mathcal U}
\newcommand{\cB}{\mathcal B}
\newcommand{\cF}{\mathcal F}

\newcommand{\cA}{\mathcal A}
\newcommand{\cC}{\mathcal C}
\newcommand{\cD}{\mathcal D}
\newcommand{\cH}{\mathcal H}
\newcommand{\cS}{\mathcal S}
\newcommand{\cM}{\mathcal M}
\newcommand{\cP}{\mathcal P}
\setlist[enumerate,1]{label=\textup{(\roman*)},leftmargin=2.2em,itemsep=2pt,topsep=4pt}
\title[Unavoidable flats and hereditary families]{Unavoidable flats and minimal infinite hereditary families of matroids}
\author{Wayne Ge}
\address{Auburn University, Auburn, AL}
\email{yig0001@auburn.edu}
\date{December 24, 2026}

\begin{document}
\begin{abstract}
Let $\mathcal{F}$ be a hereditary family of simple matroids, that is, a family closed under taking flats. Fix $a\ge1$ and assume that each $M$ in $\mathcal{F}$ can be covered by a bounded number of flats of rank at most $a$, where the bound depends only on the rank of $M$. A set $\mathcal{S}$ of matroids is unavoidable in $\mathcal{F}$ if every member of sufficiently large rank has a flat in $\mathcal{S}$. We prove that $\mathcal{S}$ is unavoidable in $\mathcal{F}$ precisely when it meets every minimal infinite hereditary subfamily of $\mathcal{F}$. We conjecture that the only minimal infinite hereditary families of simple matroids are the class of free matroids and, for each finite field, the classes of projective and affine geometries. We show that this conjecture is equivalent to a weaker form of Geelen's Ramsey-type conjecture on unavoidable flats.
\end{abstract}
\maketitle

\section{Introduction}\label{sec:intro}

We consider finite simple graphs and simple matroids up to isomorphism. A graph family is \emph{hereditary} if it is closed under taking induced subgraphs. An infinite hereditary family is \emph{minimal infinite} if each proper hereditary subfamily is finite. Lozin~\cite[Theorems~2--4]{Lozin23} recorded the following equivalent formulations of Ramsey's theorem~\cite{Ramsey}.

\begin{theorem}\label{thm:graphs}
The following two assertions are equivalent.
\begin{enumerate}
\item\label{it:ramsey} For each $n\ge1$, every sufficiently large graph contains $K_n$ or $\overline{K_n}$ as an induced subgraph.
\item\label{it:lozin} The only minimal infinite hereditary families of graphs are $\{K_n:n\ge0\}$ and $\{\overline{K_n}:n\ge0\}$.
\end{enumerate}
\end{theorem}

A set $\cS$ of graphs is \emph{unavoidable} if, for some integer $N\ge0$, every graph of order at least $N$ has an induced subgraph in $\cS$. The least $N$ is its \emph{threshold}. By Ramsey's theorem, a set is unavoidable if and only if it meets both $\{K_n:n\ge0\}$ and $\{\overline{K_n}:n\ge0\}$. For $s,t\ge2$, $\{K_s,\overline{K_t}\}$ is an inclusion-minimal unavoidable set. Its threshold is the Ramsey number $R(s,t)$.

We follow Oxley~\cite{Oxley} for matroid terminology. The analogue of an induced subgraph is a \emph{flat}, a set containing every point it spans. We identify a flat $F$ of $M$ with $M|F$. A rank-$n$ \emph{independent flat} gives the free matroid $U_{n,n}$.

A matroid family $\cF$ is \emph{hereditary} if it is closed under taking flats. A set $\cS$ of matroids is \emph{unavoidable} in $\cF$ if, for some integer $N\ge0$, every $M\in\cF$ with $r(M)\ge N$ has a flat in $\cS$. The least such $N$ is the \emph{threshold} of $\cS$ in $\cF$.

For $n\ge2$, no finite set $\cS$ of rank-$n$ matroids is unavoidable among all simple matroids. Choose a prime power $q$ larger than the size of every member of $\cS$. For $r\ge n$, each rank-$n$ flat of $\PG(r-1,q)$ has at least $q+1$ points.

Counting points amounts to covering a matroid by rank-one flats. More generally, an \emph{$a$-covering} of $M$ is a collection of flats of rank at most $a$ covering $E(M)$. The \emph{$a$-covering number} $\tau_a(M)$ is the minimum size of such a covering. A family has \emph{finite $a$-covering growth} if, for each $k$, there is a bound $b_k$ such that $\tau_a(M)\le b_k$ for every rank-$k$ member $M$. For $a=1$ this is \emph{finite growth rate}. Since $\tau_1(M)=|E(M)|$, finite growth rate is equivalent to having finitely many members at each rank.

The following result links the problem of finding unavoidable flats to that of determining minimal infinite hereditary families.

\begin{theorem}\label{thm:main}
Let $\cF$ be a hereditary family of simple matroids and let $\cS$ be a set of simple matroids. The following are equivalent.
\begin{enumerate}
\item\label{it:meets} $\cS$ meets every minimal infinite hereditary family contained in $\cF$.
\item\label{it:growth} $\cS$ is unavoidable in every hereditary subfamily of $\cF$ with finite growth rate.
\item\label{it:covering} For every positive integer $a$, $\cS$ is unavoidable in every hereditary subfamily of $\cF$ with finite $a$-covering growth.
\end{enumerate}
\end{theorem}

The threshold may depend on the family. In a fixed hereditary family of finite $a$-covering growth, we can recover the minimal infinite hereditary families from the finite unavoidable sets alone.

\begin{theorem}\label{thm:hitting}
Fix a positive integer $a$ and let $\cF$ be a hereditary family of simple matroids with finite $a$-covering growth.
\begin{enumerate}
\item\label{it:hit} A set of matroids is unavoidable in $\cF$ if and only if it meets every minimal infinite hereditary family contained in $\cF$.
\item\label{it:finite} Let $n\ge1$. Every unavoidable set in $\cF$ with threshold at most $n$ contains a finite unavoidable subset with threshold at most $a(n-1)+1$.
\item\label{it:reverse} The minimal infinite hereditary families in $\cF$ are precisely the inclusion-minimal families $\cC\subseteq\cF$ meeting every finite unavoidable set in $\cF$.
\end{enumerate}
\end{theorem}

Finiteness at each rank gives an elementary proof of the equivalence of Theorem~\ref{thm:main}\ref{it:meets} and~\ref{it:growth}. The difficulty in proving~\ref{it:covering} is that one rank-$a$ flat may require arbitrarily many flats of smaller rank to cover it.

Our main technical result, Theorem~\ref{thm:reduction}, reduces covering bounds to point bounds. Suppose $M$ has no rank-$m$ independent flat and, for each $k\ge1$, the rank-$k$ flats of $M$ have $a$-covering number at most $g(k)$. By passing from $a$-coverings to $(a-1)$-coverings and iterating, we find a single flat $P$ in which the size of every rank-$k$ flat is bounded in terms of $a$, $m$, $g$, and $k$. The \emph{corank} $r(M)-r_M(P)$ of $P$ is bounded in terms of $a$ and $m$ alone.

Suppose that $\cS$ is unavoidable in $\cF$ with threshold at most $n$. It is worth pointing out that to prove Theorem~\ref{thm:hitting}\ref{it:finite}, it suffices to find a bound $b$ such that every member of $\cF$ of rank $a(n-1)+1$ has a rank-$n$ flat with at most $b$ points. The members of $\cS$ with at most $b$ points then form a finite unavoidable set. Theorem~\ref{thm:small} gives a sharp bound for this purpose and may be of independent interest. It asserts that every simple matroid $M$ of rank at least $a(n-1)+1$ has a rank-$n$ flat with at most $\tau_a(M)$ points.

Our study of minimal infinite hereditary families was motivated by Jim Geelen's conjectures on unavoidable flats~\cite{Geelen21,GeelenRamsey21}. Let $\cU$ be the class of free matroids. For each prime power $q$, let $\cP(q)$ and $\cA(q)$ be the classes of projective and affine geometries over $\GF(q)$, respectively. We include the empty matroid in each class. We call these the \emph{canonical classes}. A matroid is \emph{canonical} if it belongs to one of them.

\begin{conjecture}[Geelen~\cite{GeelenRamsey21}, see {\cite[Conjecture~1.2]{Ge26}}]\label{conj:geelen}
For all integers $\ell\ge2$ and $n\ge1$, every simple matroid of sufficiently large rank with at most $\ell$ points on each line has a rank-$n$ canonical flat.
\end{conjecture}

Each canonical class is hereditary with one member of each rank, hence minimal infinite. We propose the following analogue of Theorem~\ref{thm:graphs}\ref{it:lozin}.

\begin{conjecture}\label{conj:classification}
The minimal infinite hereditary families of simple matroids are precisely the canonical classes.
\end{conjecture}

By Corollary~\ref{cor:canonical}, Conjecture~\ref{conj:classification} is equivalent to the following assertion. For every $a,n\ge1$, the rank-$n$ canonical matroids are unavoidable in every hereditary family of finite $a$-covering growth. On the one hand, for $a\ge2$ the assertion applies even to families with arbitrarily long lines. No fixed $\ell$ in Geelen's conjecture covers such a family. On the other hand, take $a=1$ and fix $n$. The threshold may depend on the entire growth rate function $g$, where $g(k)$ bounds the number of points in a rank-$k$ member. Geelen's conjecture asks that $g(2)$ alone suffice. Thus a counterexample to Conjecture~\ref{conj:classification} would also disprove Geelen's conjecture.

In Section~\ref{sec:min}, we deduce Theorems~\ref{thm:main} and~\ref{thm:hitting} from two covering results, Theorems~\ref{thm:reduction} and~\ref{thm:small}. These results, which we prove in Section~\ref{sec:covers}, may be of independent interest to matroid theorists. In Section~\ref{sec:canonical} we give two equivalent formulations of Conjecture~\ref{conj:classification} in terms of unavoidable canonical flats and show that it follows from Geelen's conjecture. We then discuss how known results on unavoidable flats~\cite{Ge26,GK24,GKN26} support Conjecture~\ref{conj:classification}.

\section{Unavoidable sets and minimal families}\label{sec:min}

We first relate minimality to finiteness at each rank.

\begin{lemma}\label{lem:cofinite}
Let $\cM$ be a minimal infinite hereditary family of simple matroids. Each $N\in\cM$ is a flat of all but finitely many members of $\cM$. Moreover, $\cM$ has finite growth rate and unbounded rank.
\end{lemma}
\begin{proof}
The members of $\cM$ with no flat isomorphic to $N$ form a proper hereditary subfamily, hence a finite set. This subfamily contains every rank-$r(N)$ member of $\cM$ except $N$. Thus $\cM$ has finitely many members at each rank, so $\cM$ has finite growth rate and the ranks are unbounded.
\end{proof}

If $\cF$ is a family of matroids and $k$ is a nonnegative integer, the \emph{rank-$k$ slice} of $\cF$ consists of all rank-$k$ matroids in $\cF$.

\begin{lemma}\label{lem:extraction}
Let $\cF$ be an infinite hereditary family of simple matroids with only finitely many members of each rank. Then $\cF$ contains a minimal infinite hereditary family.
\end{lemma}
\begin{proof}
Order the infinite hereditary subfamilies of $\cF$ by inclusion. Let $\{\cF_i:i\in I\}$ be a nonempty chain of such subfamilies, and let $\cF'=\bigcap_{i\in I}\cF_i$. Each $\cF_i$ has unbounded rank, since $\cF$ has only finitely many members of each rank. By heredity, each $\cF_i$ therefore has a member of every rank.

Fix $k$. The rank-$k$ slices of the families $\cF_i$ form a chain of nonempty subsets of the finite rank-$k$ slice of $\cF$. A slice of smallest cardinality is contained in all the others, so their intersection is nonempty. This holds at every rank. Thus $\cF'$ is an infinite hereditary lower bound for the chain $\{\cF_i:i\in I\}$. Zorn's lemma gives a minimal infinite hereditary subfamily~of~$\cF$.
\end{proof}

Our main technical result is the following. While its proof is deferred to Section~\ref{sec:covers}, we use it to prove Theorem~\ref{thm:main} in this section. Here $\mathbb N=\{1,2,\ldots\}$.

\begin{theorem}\label{thm:reduction}
Let $a,m$ be positive integers. For every function $g\colon\mathbb N\to\mathbb N$, there is a function $h\colon\mathbb N\to\mathbb N$ with the following property. Suppose that $M$ is a simple matroid with no rank-$m$ independent flat and that
\[
\tau_a(M|F)\le g(k)\qquad\text{for every flat $F$ of $M$ of positive rank $k$.}
\]
Then $M$ has a flat $P$ of corank at most $(m-1)\bigl(\binom{a+1}{2}-1\bigr)$ such that every flat of $M|P$ of positive rank $k$ has at most $h(k)$ points.
\end{theorem}

\begin{proof}[Proof of Theorem~\ref{thm:main}]
Assume \ref{it:meets} and let $\cD\subseteq\cF$ be hereditary with finite growth rate. The members of $\cD$ with no flat in $\cS$ form a hereditary family $\cD'$. If $\cD'$ were infinite, Lemma~\ref{lem:extraction} would give a minimal infinite hereditary family disjoint from $\cS$, a contradiction. Therefore, $\cD'$ is finite and has bounded rank. This proves~\ref{it:growth}. Conversely, \ref{it:growth} implies \ref{it:meets} by Lemma~\ref{lem:cofinite}. This proves that \ref{it:meets} and \ref{it:growth} are equivalent.

Assume \ref{it:growth} and let $\cD\subseteq\cF$ be hereditary with finite $a$-covering growth. Since $\cD\cap\cU$ is hereditary and has finite growth rate, by~\ref{it:growth} we may choose $m\ge1$ such that $\cS$ has threshold at most $m$ in $\cD\cap\cU$.

For each $k\ge1$, choose a positive integer $g(k)$ bounding $\tau_a$ at rank $k$ in $\cD$. Since $\cD$ is hereditary, this bound holds for every rank-$k$ flat of every member of $\cD$.

Let $\cH$ consist of the members of $\cD$ with no rank-$m$ independent flat. Apply Theorem~\ref{thm:reduction} with this $g$ to obtain a function $h$ and, for each $M\in\cH$, a flat $P_M$. Let $\cB$ consist of all flats of the matroids $M|P_M$ for $M\in\cH$. Then $\cB$ is a hereditary subfamily of $\cD$. Since the same $h$ works for every $M\in\cH$, each member of $\cB$ of positive rank $k$ has at most $h(k)$ points. Thus $\cB$ has finite growth rate.

By~\ref{it:growth}, $\cS$ is unavoidable in $\cB$, say with threshold $t$. Since a flat of a flat is a flat, $\cS$ has threshold at most $t+(m-1)\bigl(\binom{a+1}{2}-1\bigr)$ in $\cH$. Each $M\in\cD-\cH$ has a rank-$m$ independent flat in $\cD\cap\cU$ and hence a flat in $\cS$. This proves \ref{it:covering}. Conversely, \ref{it:covering} implies \ref{it:growth} by taking $a=1$. Thus \ref{it:growth} and \ref{it:covering} are equivalent, and this finishes the proof.
\end{proof}

For Theorem~\ref{thm:hitting}\ref{it:finite} we use the following theorem, also proved in Section~\ref{sec:covers}.

\begin{theorem}\label{thm:small}
Let $a,n\ge1$ be integers. If $M$ is simple and $r(M)\ge a(n-1)+1$, then $M$ has a rank-$n$ flat $F$ with $|F|\le\tau_a(M)$.
\end{theorem}
\begin{proof}[Proof of Theorem~\ref{thm:hitting}]
Suppose that $\cS$ is an unavoidable set in $\cF$. Then $\cS$ is unavoidable in every subfamily of $\cF$ with unbounded rank. Let $\cM\subseteq\cF$ be a minimal infinite hereditary family. By Lemma~\ref{lem:cofinite}, $\cM$ has unbounded rank, so some member of $\cM$ has a flat in $\cS$. By heredity, this flat belongs to $\cM$. Thus $\cS$ meets $\cM$.

Conversely, suppose that $\cS$ meets every minimal infinite hereditary family contained in $\cF$. Since $\cF$ itself has finite $a$-covering growth, $\cS$ is unavoidable in $\cF$ by Theorem~\ref{thm:main}\ref{it:covering}. This proves~\ref{it:hit}.

For \ref{it:finite}, suppose $\cS$ has threshold at most $n$. Let $R=a(n-1)+1$ and let $b$ bound $\tau_a$ at rank $R$ in $\cF$. The members of $\cS$ with at most $b$ points form a finite set $\cS_0$. By Theorem~\ref{thm:small}, each rank-$R$ member $M$ of $\cF$ has a rank-$n$ flat $F$ with at most $b$ points. By heredity, $M|F$ belongs to $\cF$ and hence has a flat in $\cS$. This flat has at most $b$ points and so belongs to $\cS_0$. Since every member of rank at least $R$ has a rank-$R$ flat, $\cS_0$ has threshold at most $R$.

For~\ref{it:reverse}, let $\cC$ be a subfamily of $\cF$. It suffices to prove that $\cC$ meets every finite unavoidable set in $\cF$ if and only if $\cC$ contains a minimal infinite hereditary family. 

Suppose that $\cC$ contains a minimal infinite hereditary family $\cM$. By~\ref{it:hit}, every unavoidable set in $\cF$ meets $\cM$ and hence meets $\cC$. Conversely, suppose that $\cC$ meets every finite unavoidable set in $\cF$. If $\cC$ contains no minimal infinite hereditary family, then each minimal infinite hereditary family $\cM\subseteq\cF$ has a member outside $\cC$. Thus $\cF-\cC$ meets every such $\cM$. By~\ref{it:hit}, $\cF-\cC$ is unavoidable in $\cF$. By~\ref{it:finite}, it contains a finite unavoidable set $\cS_0$. But $\cS_0\cap\cC=\varnothing$, a contradiction. This proves~\ref{it:reverse}.
\end{proof}

Without the covering hypothesis, all three conclusions can fail. Let $\cF$ consist of the free matroids and all flats of $G_r=\PG(r-1,q_r)$ for $r\ge2$, where the $q_r$ are distinct prime powers.

Since every line of $G_r$ has $q_r+1$ points, the only common flats of distinct $G_r$ are $U_{0,0}$ and $U_{1,1}$. Thus each nonfree member of $\cF$ is a flat of only finitely many members of $\cF$, all flats of a single $G_r$. By Lemma~\ref{lem:cofinite}, $\cU$ is the only minimal infinite hereditary family in $\cF$.

To see why~\ref{it:hit} fails, note that $\{U_{2,2}\}$ meets $\cU$. The geometries $G_r$ have arbitrarily large rank and none has a two-point line, so $\{U_{2,2}\}$ is not unavoidable in $\cF$.

Every finite unavoidable set in $\cF$ contains $U_{0,0}$ or $U_{1,1}$, since each matroid of rank at least two is a flat of at most one $G_r$. Thus the unavoidable set $\{U_{2,\ell}:\ell\ge 2\}$ has no finite unavoidable subset, and hence~\ref{it:finite} fails. Moreover, the proper subfamily $\{U_{0,0},U_{1,1}\}$ of $\cU$ meets every finite unavoidable set. Thus~\ref{it:reverse} also fails.

\section{From coverings to points}\label{sec:covers}

The two covering theorems proved in this section may be of independent interest to matroid theorists. Following Geelen and Nelson~\cite[Section~3]{GN15}, we call a rank-$a$ flat $A$ of $M$ with $a\ge2$ \emph{$d$-thick} if $\tau_{a-1}(M|A)\ge d$. Thus, given a $d$-thick flat $A$ and fewer than $d$ proper flats of $M|A$, we can choose a point that lies outside the union of these flats. Flats $A_1,\ldots,A_n$ are \emph{mutually skew} if $r_M(\bigcup_{i=1}^n A_i)=\sum_{i=1}^n r_M(A_i)$.

\begin{lemma}\label{lem:transversal}
Let $A_1,\ldots,A_n$ be mutually skew $d$-thick rank-$a$ flats of a simple matroid $M$, where $a\ge2$. Let $W=\cl_M(\bigcup_{i=1}^n A_i)$. If $\tau_a(M|W)<d$, then $M$ has an independent flat consisting of one point from each $A_i$.
\end{lemma}

An \emph{independent transversal} of a family of sets consists of distinct representatives, one from each set, forming an independent set. By Rado's theorem~\cite[Theorem~11.2.2]{Oxley}, a finite family $(S_i:i\in I)$ has such a transversal if and only if $r(\bigcup_{i\in J}S_i)\ge |J|$ for every $J\subseteq I$.

\begin{proof}[Proof of Lemma~\ref{lem:transversal}]
Let $N=M|W$ and take a minimum $a$-covering $\cC$ of $N$. Then $|\cC|<d$. We first show the following.

\begin{sublemma}\label{claim:cover}
$\{A_1,\ldots,A_n\}\subseteq\cC$.
\end{sublemma}

Suppose $A_i\notin\cC$ for some $i$. Then, for every $C\in\cC$, the intersection $A_i\cap C$ is a flat of $M$ with $r_M(A_i\cap C)\le a-1$. Since $A_i\subseteq W=\bigcup_{C\in\cC}C$, we know $A_i=\bigcup_{C\in\cC}(A_i\cap C)$. Therefore, $\{A_i\cap C:C\in\cC\}$ is an $(a-1)$-covering of $M|A_i$ with fewer than $d$ flats, contradicting the $d$-thickness of $A_i$. Thus~\ref{claim:cover}~holds.

Let $\cC'=\cC-\{A_1,\ldots,A_n\}$. Next we show the following.

\begin{sublemma}\label{claim:rado}
For each $C\in\cC'$, there is a transversal $T_C$ of $\{A_i-C\}_{i=1}^n$ such that $T_C$ is independent in $N/C$.
\end{sublemma}

Fix $C\in\cC'$. For $K\subseteq\{1,\ldots,n\}$, let $A_K=\bigcup_{k\in K} A_k$. If $K=\{k\}$, then $A_k\not\subseteq C$. Otherwise, $\cC-\{A_k\}$ is still an $a$-covering of $N$, a contradiction. As $C$ is a flat of $N$, it follows that $r_{N/C}(A_k-C)\ge1=|K|$.

Now suppose that $|K|\ge2$. We have
\[
r_{N/C}(A_K-C)\ge r_N(A_K)-r_N(C)\ge a|K|-a\ge |K|,
\]
since the $A_i$ are mutually skew and $\min\{a,|K|\}\ge2$. Therefore, by Rado's theorem,~\ref{claim:rado}~holds.

For each $C\in\cC'$, choose a transversal $T_C$ as in~\ref{claim:rado}. We will make these transversals agree on $A_1,\ldots,A_n$, in that order.

Suppose we have chosen $x_1,\ldots,x_{i-1}$ so that every $T_C$ contains these points and is independent in $N/C$. For each $C\in\cC'$, let $t_i^C$ be the current element of $T_C\cap A_i$, and put
\[
F_i^C=A_i\cap\cl_N\bigl(C\cup(T_C-\{t_i^C\})\bigr).
\]
Since $T_C$ is independent in $N/C$, the set $C\cup(T_C-\{t_i^C\})$ does not span $t_i^C$ in $N$. Thus $F_i^C$ is a proper flat of $N|A_i$. Since $A_i$ is $d$-thick and $|\cC'|<d$, we can choose
\[
x_i\in A_i-\bigcup_{C\in\cC'} F_i^C.
\]
For each $C\in\cC'$, replace $t_i^C$ by $x_i$ in $T_C$. Our choice of $x_i$ ensures that $T_C$ is still independent in $N/C$. This completes the inductive step. If $\cC'$ is empty, choose each $x_i\in A_i$ arbitrarily.

Let $X=\{x_1,\ldots,x_n\}$. Now $X$ is independent in $N/C$ for every $C\in\cC'$, and the mutual skewness of the $A_i$ implies that $X$ is independent in $M$. It remains to show that $\cl_M(X)=X$.

Suppose $y\in\cl_M(X)-X$. Since $W$ is a flat containing $X$, we have $y\in W$, so $y$ belongs to some member of $\cC$. If $y\in A_i$ for some $i$, then $\{x_i,y\}$ is independent by simplicity. By mutual skewness, $X\cup\{y\}$ is independent, a contradiction.

Thus $y\in C$ for some $C\in\cC'$. There is a circuit $D$ of $M$ with $y\in D\subseteq X\cup\{y\}$. Since $X$ misses $C$ and $y\in C\cap\cl_N(D-\{y\})$, contracting $C$ lowers the rank of $D-\{y\}$. Thus $D-\{y\}$ is a subset of $X$ and contains a circuit of $N/C$, a contradiction. This finishes the proof.
\end{proof}

To iterate the reduction we need bounds at all ranks on the same flat. For each integer $1\le k\le r(M)$, define
\[
\tau_a^k(M)=\max\{\tau_a(M|F): F\text{ is a rank-}k\text{ flat of }M\}.
\]
When $r(M)\ge1$, note that $\tau_a^{r(M)}(M)=\tau_a(M)$ and $\tau_a^1(M)=1$. The next lemma is inspired by Geelen and Kabell~\cite[Lemma~2.7]{GK09}.

\begin{lemma}\label{lem:step}
Let $a\ge2$ and $n\ge1$. If a simple matroid $M$ has rank at least $an$ and no rank-$n$ independent flat, then $M$ has a flat $P$ of corank at most $a(n-1)$ such that
\[
\tau_{a-1}^k(M|P)\le\tau_a^{an}(M)\tau_a^k(M)
\qquad\text{for }1\le k\le r_M(P).
\]
\end{lemma}
\begin{proof}
Set $d=\tau_a^{an}(M)+1$. Take a maximal collection $\cC$ of mutually skew $d$-thick rank-$a$ flats of $M$, and let $W$ be the closure of their union. If there are at least $n$ flats in $\cC$, then let $A_1,\ldots,A_n$ be $n$ such flats and let $W'=\cl_M(\bigcup_{i=1}^n A_i)$. Because the $A_i$ are mutually skew, we know $r_M(W')=an$ and $\tau_a(M|W')\le\tau_a^{an}(M)=d-1$. By Lemma~\ref{lem:transversal}, $M$ has a rank-$n$ independent flat, a contradiction. Therefore, there are at most $n-1$ members in $\cC$ and $r_M(W)\le a(n-1)$.

Extend a basis $B_W$ of $W$ to a basis $B$ of $M$, and let $P=\cl_M(B-B_W)$. Then $P$ and $W$ together span $M$, and $r_M(P)+r_M(W)=r(M)$, so they are skew. The corank of $P$ is $r_M(W)\le a(n-1)$. By maximality of $\cC$, there is no $d$-thick rank-$a$ flat of $M$ that is contained in $P$. Therefore, every rank-$a$ flat of $M|P$ can be covered by at most $d-1$ flats of rank at most $a-1$.

Now suppose $F$ is a rank-$k$ flat of $M|P$. Then $F$ is also a flat of $M$. We know $F$ can be covered by at most $\tau_a^k(M)$ flats of $M|F$ of rank at most $a$. Each of these is a flat of $M|P$ and hence can be covered by at most $d-1$ flats of rank at most $a-1$. Therefore, $F$ can be covered by at most $(d-1)\tau_a^k(M)$ flats of rank at most $a-1$ and hence
\[
\tau_{a-1}^k(M|P)\le\tau_a^{an}(M)\tau_a^k(M),
\]
as desired.
\end{proof}

\begin{proof}[Proof of Theorem~\ref{thm:reduction}]
Set $h_a=g$. For $s=a,a-1,\ldots,2$, put
\[
h_{s-1}(k)=h_s(sm)h_s(k)\qquad\text{for all }k\ge1.
\]
We show that $h=h_1$ suffices.

Let $M$ be as in the theorem. Then $\tau_a^k(M)\le g(k)$ for $1\le k\le r(M)$. If $a=1$, take $P=E(M)$. Its corank is zero and each flat of positive rank $k$ has at most $g(k)=h_1(k)$ points.

So we may assume that $a\ge2$. Let $P_a=E(M)$. Suppose that $P_s$ is a flat chosen for some $2\le s\le a$ such that $r(M)-r_M(P_s)\le(m-1)\sum_{i=s+1}^a i$ and $\tau_s^k(M|P_s)\le h_s(k)$ for $1\le k\le r_M(P_s)$.

Suppose first that $r_M(P_s)\ge sm$. Since $M|P_s$ has no rank-$m$ independent flat, Lemma~\ref{lem:step} gives a flat $P_{s-1}$ of $M|P_s$ of corank at most $s(m-1)$ in $M|P_s$ such that
\[
\tau_{s-1}^k(M|P_{s-1})\le \tau_s^{sm}(M|P_s)\tau_s^k(M|P_s)
\le h_s(sm)h_s(k)=h_{s-1}(k)
\]
for $1\le k\le r_M(P_{s-1})$.

Otherwise, we have $r_M(P_s)<sm$. Let $P_{s-1}$ be a flat of $M|P_s$ with rank $\min\{r_M(P_s),s-1\}$. Thus $P_{s-1}$ has corank at most $s(m-1)$ in $M|P_s$. Moreover, because $r_M(P_{s-1})\le s-1$, for every $1\le k\le r_M(P_{s-1})$ we have $\tau_{s-1}^k(M|P_{s-1})=1\le h_{s-1}(k)$. In either case, $r(M)-r_M(P_{s-1})\le (m-1)\sum_{i=s}^a i$.

This process gives a flat $P=P_1$ with
\[
r(M)-r_M(P)\le(m-1)\sum_{i=2}^a i
=(m-1)\left(\binom{a+1}{2}-1\right).
\]
Since $\tau_1^k(M|P)\le h_1(k)$ for $1\le k\le r_M(P)$, every flat of $M|P$ of positive rank $k$ has at most $h(k)$ points.
\end{proof}

\begin{proof}[Proof of Theorem~\ref{thm:small}]
We induct on $a$. The result is immediate for $a=1$ since $\tau_1(M)=|E(M)|$. Suppose $a\ge2$ and let $\cC$ be a minimum $a$-covering of $M$. Choose a flat $S$ of maximum rank subject to $|S\cap C|\le1$ for every $C\in\cC$. Then $|S|\le|\cC|$. If $r_M(S)\ge n$, any rank-$n$ flat of $M|S$ suffices.

So we may assume that $r_M(S)\le n-1$. As in the proof of Lemma~\ref{lem:step}, take a flat $P$ skew to $S$ with $r_M(P)=r(M)-r_M(S)\ge(a-1)(n-1)+1$.

For each $C\in\cC$, let $X_C=P\cap\cl_M(S\cup C)$, a flat of $M|P$. For $x\in P$, let $H=\cl_M(S\cup\{x\})$. By maximality, $|H\cap C|\ge2$ for some $C\in\cC$. Since $|S\cap C|\le1$, we can choose $y\in(H\cap C)-S$. Then $x\in H=\cl_M(S\cup\{y\})\subseteq\cl_M(S\cup C)$. Thus, by submodularity and simplicity,
\begin{align*}
    r_M(S\cup C)&=r_M(H\cup C)\\
    &\le r_M(H)+r_M(C)-r_M(H\cap C)\\
    &\le r_M(S)+a-1.
\end{align*}
As $P$ is skew to $S$, so is $X_C$, and hence $r_M(X_C)\le a-1$. Since $x\in X_C$ and $x$ was arbitrary, $\{X_C:C\in\cC,\ r_M(X_C)\le a-1\}$ is an $(a-1)$-covering of $M|P$. Thus $\tau_{a-1}(M|P)\le|\cC|=\tau_a(M)$ and the result follows by induction.
\end{proof}

We note that the lower bound on $r(M)$ in Theorem~\ref{thm:small} cannot be reduced. Let $M$ be the free matroid of rank $r=a(n-1)$. Since $\tau_a(U_{r,r})=\lceil r/a\rceil$, we have $\tau_a(M)=n-1$. However, no set of at most $n-1$ points has rank $n$. The upper bound on $|F|$ is also best possible. Let $M$ be the free matroid of rank $a(n-1)+1$. Then $\tau_a(M)=n$ and every rank-$n$ flat $F$ of $M$ has exactly $n$ points.

\section{Canonical flats}\label{sec:canonical}

Recall that a matroid is canonical if it is free or isomorphic to a projective or affine geometry. For $n\ge1$, let $\cS_n$ be the set of rank-$n$ canonical matroids. We apply Theorem~\ref{thm:main} to each $\cS_n$.

\begin{corollary}\label{cor:canonical}
Let $\cF$ be a hereditary family of simple matroids and fix $a\ge1$. The following are equivalent.
\begin{enumerate}
\item\label{it:min} Every minimal infinite hereditary family contained in $\cF$ is a canonical class.
\item\label{it:points} For each $n\ge1$, $\cS_n$ is unavoidable in every hereditary subfamily of $\cF$ with finite growth rate.
\item\label{it:cover} For each $n\ge1$, $\cS_n$ is unavoidable in every hereditary subfamily of $\cF$ with finite $a$-covering growth.
\end{enumerate}
\end{corollary}
\begin{proof}
Each canonical class meets every $\cS_n$, so \ref{it:min} implies \ref{it:cover} by Theorem~\ref{thm:main}. Since $\tau_a\le\tau_1$, \ref{it:cover} implies \ref{it:points}.

Assume \ref{it:points} and let $\cM$ be a minimal infinite hereditary family contained in $\cF$. By Lemma~\ref{lem:cofinite}, $\cM$ has finite growth rate and unbounded rank. Thus, by~\ref{it:points} and heredity, $\cM$ contains a rank-$n$ canonical matroid for every positive integer $n$.

Since $\cM$ has only finitely many rank-two members, there is an integer $Q$ such that every projective or affine geometry of rank at least two in $\cM$ is over a field of order at most $Q$. Hence, among the finitely many possible canonical classes, at least one has members of arbitrarily large rank in $\cM$. By heredity, $\cM$ contains this entire canonical class. By minimality, equality holds. Therefore~\ref{it:points} implies~\ref{it:min}.
\end{proof}

For the family of all simple matroids, Corollary~\ref{cor:canonical}\ref{it:min} is Conjecture~\ref{conj:classification}. Suppose there is a minimal infinite hereditary family that is not a canonical class. Then~\ref{it:min} fails and hence so does~\ref{it:points}. Thus, for some $n$, a hereditary family with finite growth rate $g$ contains matroids of arbitrarily large rank with no rank-$n$ canonical flat. Since every line in these matroids has at most $g(2)$ points, this would disprove Conjecture~\ref{conj:geelen}.

Geelen and Kroeker~\cite[Theorem~1.2]{GK24} proved that $\cS_n$ is unavoidable over $\GF(p)$ for each prime $p$. Geelen, Kroeker, and Nelson~\cite[Main Theorem]{GKN26} extended this to every fixed finite field. Ge~\cite[Theorem~1.3]{Ge26} proved that $\cS_n$ is unavoidable in the class of matroids excluding a fixed uniform minor.

The case of an excluded uniform minor illustrates why we consider $a$-coverings. For $a\ge2$ and $b>a+1$, the class excluding $U_{a+1,b}$ contains every line, yet has finite $a$-covering growth by Geelen and Kabell~\cite[Theorem~2.6]{GK09}.

\begin{corollary}\label{cor:uniform}
Let $\cM$ be a minimal infinite hereditary family of simple matroids. If $\cM$ is not a canonical class, then for each uniform matroid $U_{a,b}$ with $1\le a\le b$, all but finitely many members of $\cM$ have a $U_{a,b}$-minor.
\end{corollary}
\begin{proof}
Suppose $\cM$ is not a canonical class and fix a uniform matroid $U_{a,b}$. If no member of $\cM$ has a $U_{a,b}$-minor, then, by Ge's result~\cite[Theorem~1.3]{Ge26} and Corollary~\ref{cor:canonical}, $\cM$ is a canonical class, a contradiction. Thus some member of $\cM$ has a $U_{a,b}$-minor. By Lemma~\ref{lem:cofinite}, that member is a flat of all but finitely many members of $\cM$.
\end{proof}

\section*{Acknowledgments}
The author thanks Dylan Douthitt and Jagdeep Singh for discussions on minimal infinite hereditary families, and Jim Geelen and Matthew Kroeker for conversations on unavoidable flats. The author also thanks Geelen for suggesting the current formulation of Corollary~\ref{cor:canonical}, which can be applied within a fixed hereditary family.

\medskip
\noindent\textbf{AI declaration.} OpenAI's ChatGPT (6.3 Astra) was used to edit the paper and check proofs and references. It corrected several errors in an initial draft written by the author and suggested the example following the proof of Theorem~\ref{thm:hitting}. It proposed the sharp bound in Theorem~\ref{thm:small}, which improved an earlier bound proved by the author. The author checked all the final arguments and takes full responsibility for them.

\end{document}